\documentclass[12pt]{article}

\usepackage[T1]{fontenc}
\usepackage{lmodern}
\usepackage{microtype}
\usepackage{amsmath,amssymb,amsthm,mathtools}
\usepackage{enumitem}
\usepackage[margin=25mm]{geometry}
\usepackage{hyperref}
\usepackage[nameinlink,noabbrev]{cleveref}
\usepackage{mathrsfs}
\usepackage{algpseudocode}
\usepackage{algorithm}
\usepackage{longtable,array}
\usepackage[dvipsnames]{xcolor}
\usepackage{tikz}
\usetikzlibrary{arrows.meta}
\usepackage{tcolorbox}

\hypersetup{
  colorlinks=true,
  linkcolor=blue!50!black,
  citecolor=blue!50!black,
  urlcolor=blue!50!black,
  pdftitle={Computing the Euclidean Hausdorff Distance via the Log-Sum-Exp Smoothing Approximation}
}

\newtheorem{theorem}{Theorem}[section]
\newtheorem{proposition}[theorem]{Proposition}
\newtheorem{lemma}[theorem]{Lemma}
\newtheorem{corollary}[theorem]{Corollary}
\theoremstyle{definition}
\newtheorem{definition}[theorem]{Definition}
\newtheorem{example}[theorem]{Example}
\theoremstyle{remark}
\newtheorem{remark}[theorem]{Remark}

\newcommand{\D}{\mathrm d}
\newcommand{\R}{\mathbb R}
\newcommand{\N}{\mathbb N}

\newcommand{\argminn}{\operatorname*{argmin}}

\newcommand{\dist}{\operatorname{dist}}

\begin{document}

\title{Computing the Euclidean Hausdorff Distance via Log-Sum-Exp Smoothing}
\author{Blake Cecil, Yunjia Kou, and Kevin R. Vixie}

\maketitle

\begin{abstract}
	The Euclidean Hausdorff distance measures how closely point clouds can be aligned under Euclidean isometries. Computing this distance can be phrased as a non-smooth, non-convex, optimization problem over the Euclidean isometry group. We study a two-parameter smooth approximation to this problem with finite point sets. We show that this smooth relaxation has good properties. In particular we establish consistency of the smooth approximation's global minimizers, and show that the Riemannian Trust Region (RTR) algorithm converges to critical points of the relaxation. However, we also construct examples illustrating that this smoothing introduces spurious local minima not shared by the Euclidean-Hausdorff distance. To rectify this we establish that the diameter of the basins of attraction for these spurious local minima shrinks to zero as the approximation parameter is increased, and that for any critical point of the relaxation there will be a point nearby that delivers a decrease in the cost function. This allows us to escape these bad critical points by adding randomization to the RTR algorithm. We provide numerical experiments and find that in low dimensions this problem is remarkably well behaved. We frequently find global optimizers to the unrelaxed problem. Our code and experiments are available at \url{https://github.com/bcecil2/smooth-deh} .
\end{abstract}

\tableofcontents

\section{Introduction}

The guiding motivation for this somewhat unusual expository
introduction is to provide a map to the paper for those that want to
know and understand in some detail what the paper says, but might not
want (or don't have the time ) to parse all the (at times, slightly
intricate) arguments in Section~\ref{sec-proofs}.

\subsection{Set Comparisons and the Hausdorff Distance}
\label{sec:set-compare}

The central question in many spatial data problems often reduces to
comparison of shapes of one sort or another. The case of subsets of
$\R^2$ and $\R^3$ is especially prevalent due to the importance of
signal processing and image analysis.

\begin{figure}[htp!]
\centering
\includegraphics[width=0.85\textwidth]{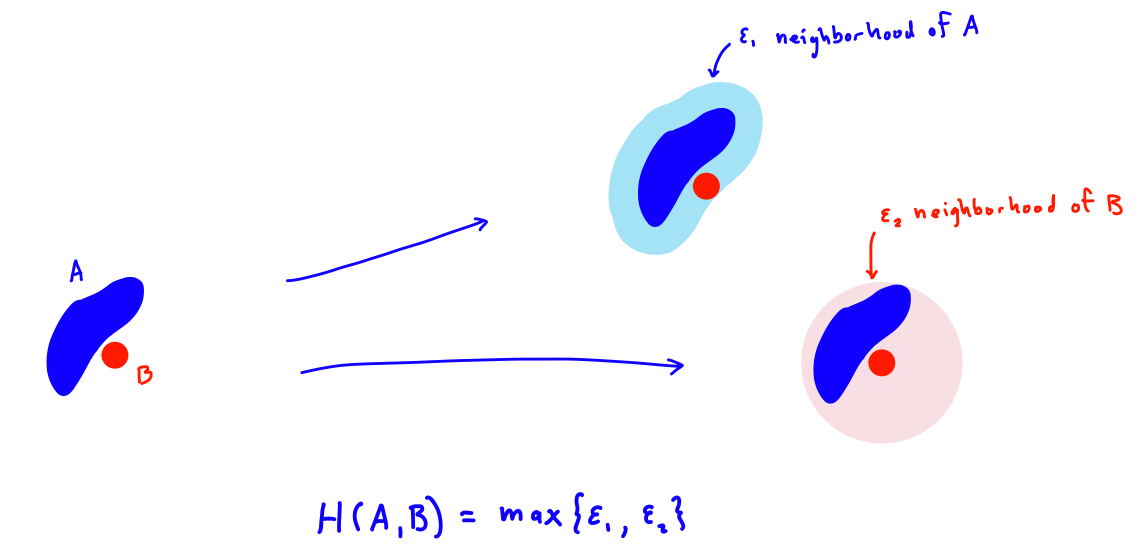} 
\caption{\label{hausdorff-neighborhood} The Hausdorff distance is the
  smallest size of neighborhood that works for both A and B. That is,
  $H(A,B) = \inf\left\{\epsilon \;| \;\;B \subset \{x | \dist(A,x)
    \leq \epsilon\}\text{ and } A\subset \{x | \dist(B,x) \leq
    \epsilon\right\}$}
\end{figure}

One very common metric on spaces of subsets is the Hausdorff
distance. Figure~\ref{hausdorff-neighborhood} illustrates this
distance on two fairly simple sets in $\R^2$. If we define
$N(A,\epsilon)$ to be all the points whose distance from $A$ is less
than or equal to $\epsilon$ (the closed neighborhood of $A$ with
radius $\epsilon$), then for closed sets $A$ and $B$, $H(A,B)$ is the
smallest $\epsilon$ such that both $A\subset N(B,\epsilon)$ and
$B\subset N(A,\epsilon)$.

\begin{figure}[htp!]
\centering
\includegraphics[width=0.65\textwidth]{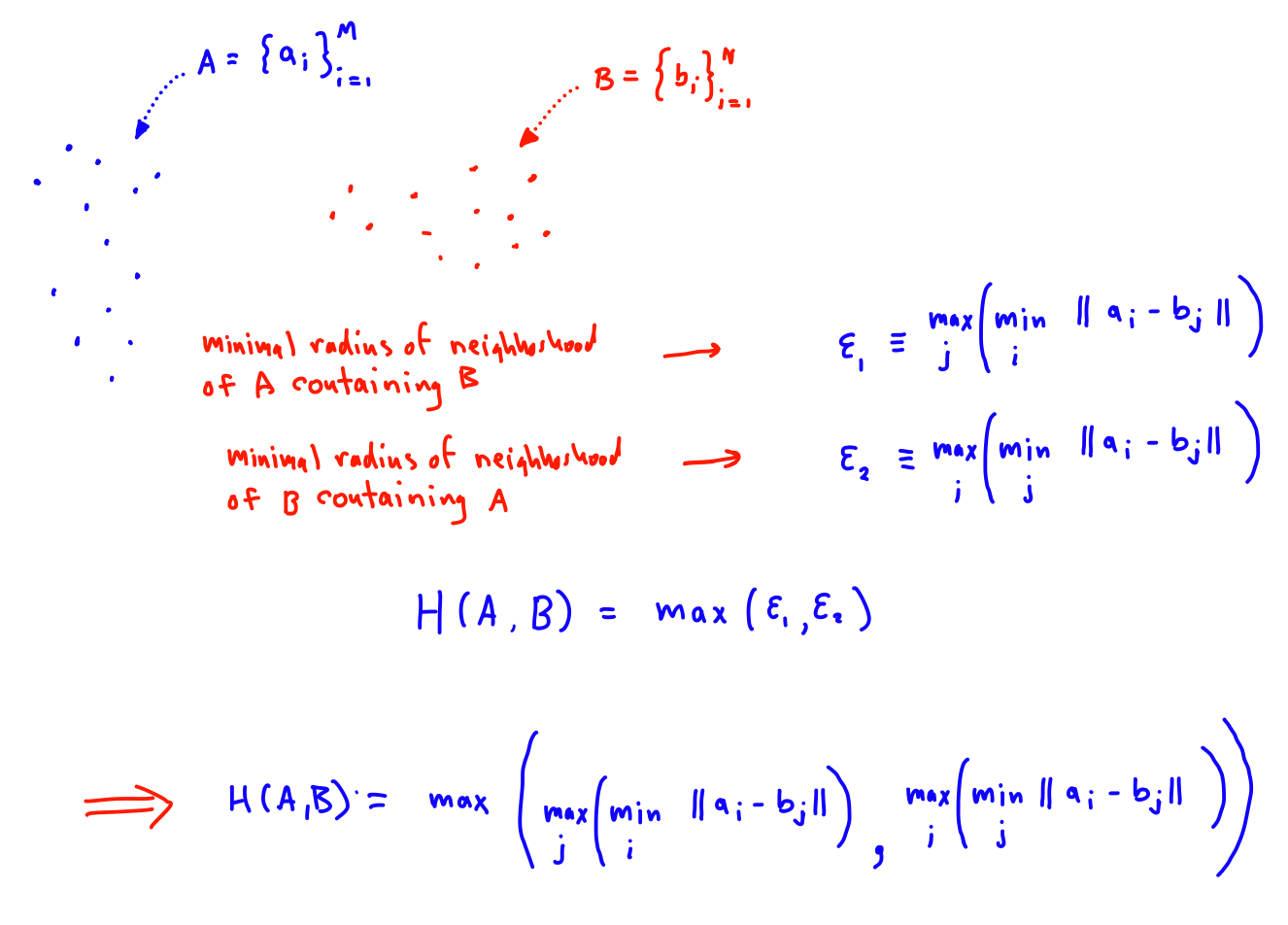} 
\caption{\label{hausdorff-discrete} The Hausdorff distance for discrete
  sets using max's and min's over the finite sets.}
\end{figure}

The second equivalent way of defining the Hausdorff distance between
two sets involves consecutive max's and min's and is illustrated in
Figure~\ref{hausdorff-discrete} in the case our sets are discrete and
finite. (We focus on the discrete set case in this paper.)

\begin{figure}[htp!]
\centering
\includegraphics[width=0.65\textwidth]{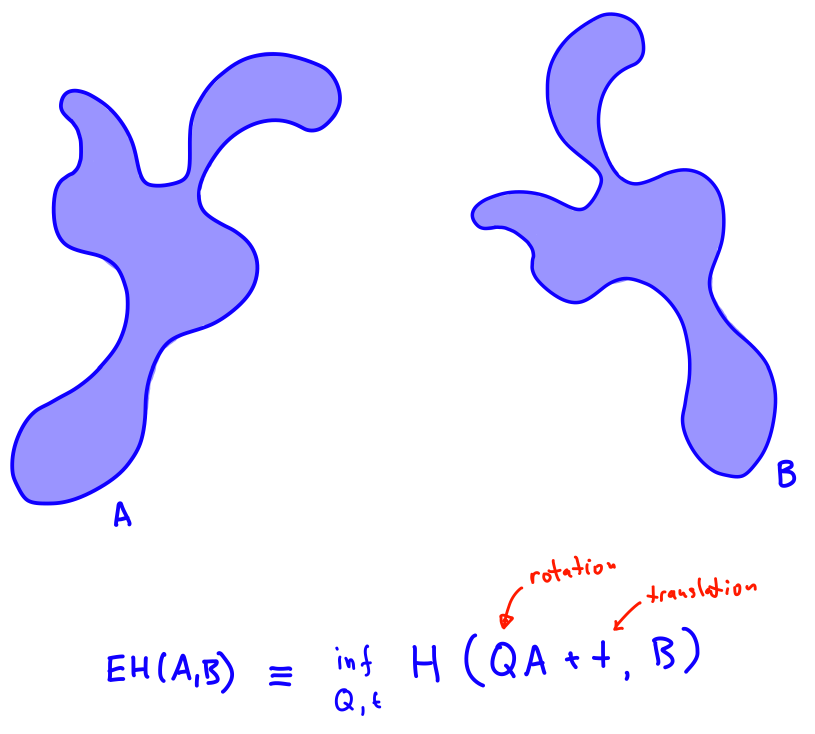} 
\caption{\label{euclidean-hausdorff} The Euclidean Hausdorff distance
  finds is the smallest Hausdorff distance between the two sets over
  all possible rotations (and reflections) and translations. In the
  sets shown here, reflections are not needed to minimize the Hausdorff
  distance.}
\end{figure}

\begin{figure}[htp!]
\centering
\includegraphics[width=0.75\textwidth]{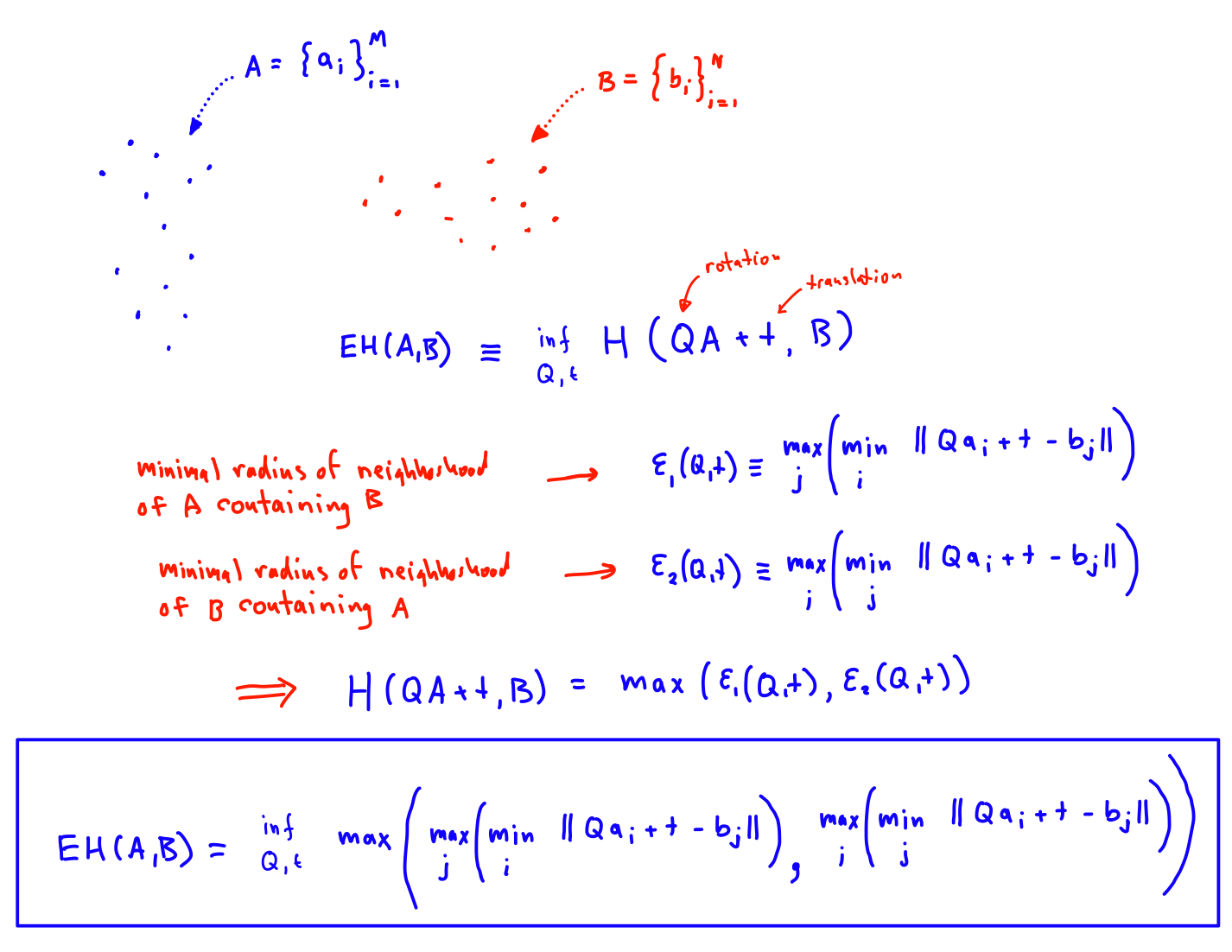} 
\caption{\label{discrete-EH} The Euclidean Hausdorff in the case that
  the two sets are discrete. Note that each of the things we are
  max'ing and min'ing are continuous functions of $Q$ and $t$ (in fact
  they are differentiable almost everywhere as well).}
\end{figure}

Using the Hausdorff distance as a metric on sets we can then speak of the distance between two sets. Under this notion of distance it is natural to call two sets $A,B$ equivalent if there exists an isometry $(Q,t)$, where $Q$ is an orthogonal matrix and $t$ is a translation vector, such that their hausdorff distance is zero. This is illustrated in Figure~\ref{euclidean-hausdorff}. Finding such an alignment of two sets can then be framed as an optimization problem on $O(n) \times \mathbb{R}^n$  Figure~\ref{discrete-EH} illustrates the case (and gives the objective function for) discrete sets. The objective function
\[ H_{A,B}(Q,t) \equiv \max \left( \max_j ( \min_i ||Qa_i + t -
b_j||), \max_i ( \min_j ||Qa_i + t - b_j||)\right) \]
tends to generate both sharp peaks and troughs (think of $-|x|$ and $|x|$
at the point $x=0$).

This nonsmoothness motivates the next section!

\subsection{Smoothing the Nonsmooth EH Objective}
\label{sec:EH-is-non-smooth}

\begin{figure}[htp!]
\centering
\includegraphics[width=0.65\textwidth]{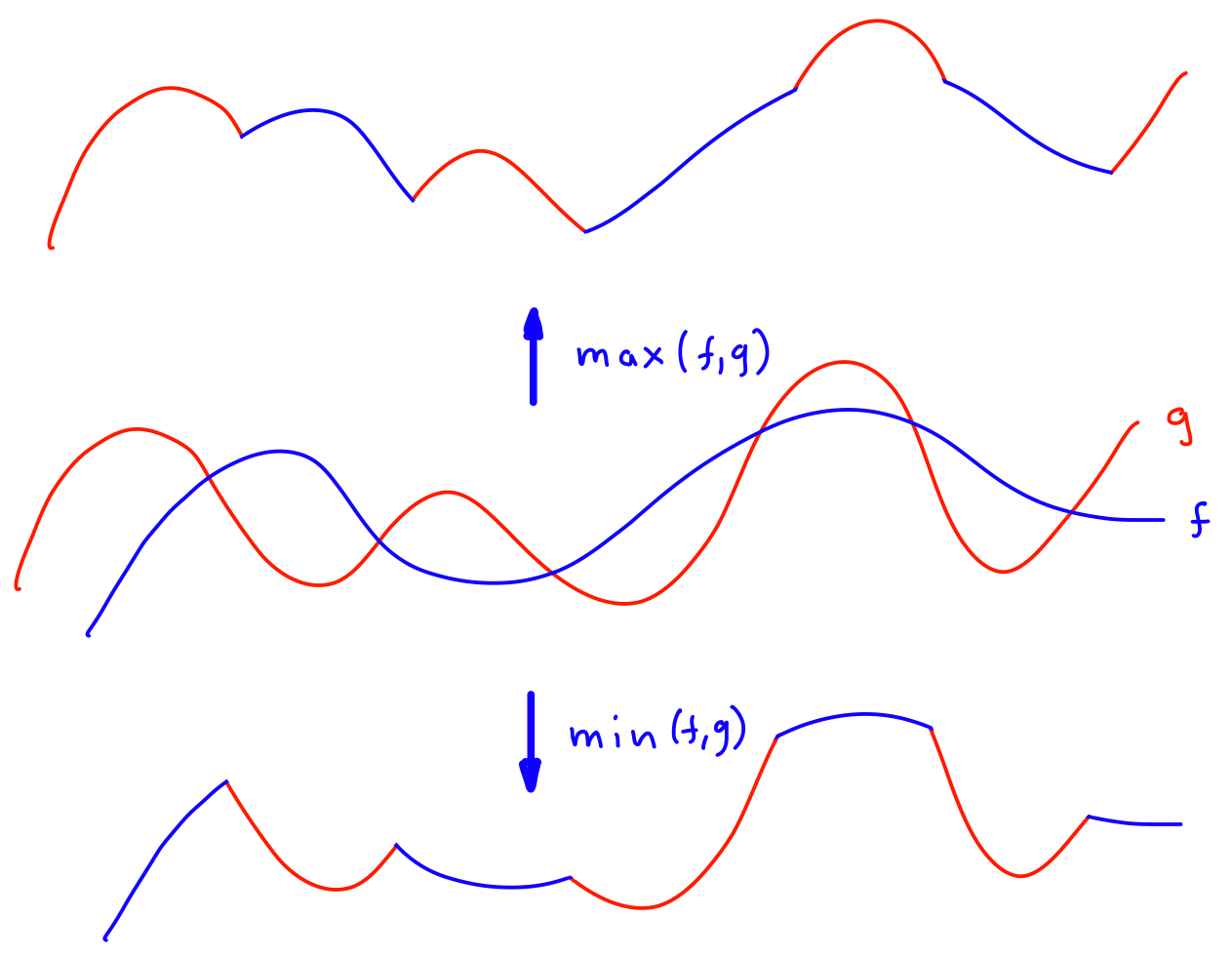} 
\caption{\label{max-min} A simple illustration that max and min functions generate
  non-smoothness.}
\end{figure}

Because, for sets $A$ and $B$ in $\R^n$,
\[ EH(A,B) = \inf_{(Q,t)\in O(n)\times\R^n} H_{A,B}(Q,t)\] and, as we
saw in the last section, this objective function can have complicated
nonsmoothness due to the $\max \max \min$ structure (see Figure~\ref{max-min} for a simple example), making
numerical minimization more difficult, we are motivated to use smooth
approximations to $\max$ and $\min$.

The smooth approximation we study here is the log-sum-exp approximation
to $\max$ and $\min$, given by the following expression,
\[LSE_\alpha(x,y) \equiv \frac{1}{\alpha} \ln (e^{\alpha x} + e^{\alpha y}). \]
To see how this works, suppose that $x > y$. Then, calculating,
\[\frac{1}{\alpha} \ln (e^{\alpha x} + e^{\alpha y}) = \frac{1}{\alpha} \ln \left(e^{\alpha x} (1 + \frac{e^{\alpha y}}{e^{\alpha x}}) \right) = x +\frac{1}{\alpha}\ln \left(1 + e^{-\alpha (x-y)} \right)\]
so that if $\alpha (x-y)$ is big,  $LSE_\alpha(x,y)$ is very close to $\max(x,y)$.
We conclude that
\[LSE_\alpha(x,y)\underset{\alpha\rightarrow\infty}{\rightarrow}\max(x,y).\]

\begin{tcolorbox}
  Note that the LSE approximation works just as well on more than two arguments and is defined
  \[LSE_\alpha(\{x_i\}_i^N) = \frac{1}{\alpha} \ln \left(\sum_{i=1}^N e^{\alpha x_i} \right).\]
  Likewise, the approximate $\min(\{x_i\}_i^N)$ is just $-LSE_\alpha(\{-x_i\}_i^N)$.
\end{tcolorbox}

\begin{remark}
  Note that while $LSE_\alpha$ solves the the nonsmoothness of $\max$
  and $\min$, to get smoothness in the objective function, we have to
  also use the smoothing (at the origin) of $||x||$ provided by
  $||x||^2$. This does not change the Q and t at which the objective
  function is minimized.
\end{remark}

\subsection{Key Inequality and Results}
\label{sec:key-inequality}

We now drop the $A$ and $B$ in $H_{A,B}(Q,t)$ and use $H(Q,t)$ instead. Using the LSE approximations for the $\max$ and $\min$, and defining 
\[ E(\alpha,\beta) \equiv \max\left\{\frac{\log \max\{M,N\}}{\beta},\frac{\log(M+N)}{\alpha}\right\} \]
we get the key inequality
\[H(Q,t) - E(\alpha,\beta) \leq f_{\alpha,\beta}(Q,t) \leq H(Q,t) + E(\alpha,\beta).\]
The details of the proof are in Section~\ref{sec-proofs}.
\begin{tcolorbox}
  Note that this inequality tells us that
  \begin{enumerate}
  \item $f_{\alpha,\beta}(Q,t)$ approximates $H(Q,t)$ uniformly, and that
  \item the error incurred by using the smooth approximation converges to zero as we send $\alpha$ and $\beta$ to $\infty$.
  \end{enumerate}
\end{tcolorbox}
Our main results -- (1) that the global minimizers for
$f_{\alpha,\beta}(Q,t)$ converge to the global minimizers for $H(Q,t)$
and (2) that we can escape the spurious local minima introduced by
$f_{\alpha,\beta}(Q,t)$-- come from using this inequality.

\subsubsection{Key Result: Consistency of Global Minimizers}
\label{sec:compact-sublevels}
The sub level sets $\{(Q,t) \,| \  f_{\alpha,\beta}((Q,t) \leq f(Q_0,t_0) \}$ are compact for any choice of $(Q_0,t_0)$. Boumal \cite[Proposition 6.31]{Boumal2023} shows that this is sufficient to guarantee good behavior when the Riemannian Trust Region (RTR) method is used to solve the smooth relaxation.

\subsubsection{Key Result: Consistency of Global Minimizers}
\label{sec:consistent-result}

Due fairly directly to the uniform approximation of $H$ by
$f_{\alpha,\beta}$, we get that global minimizers $x_{\alpha,\beta}$
of $f_{\alpha,\beta}$ accumulate on global minimizers of $H$.

\subsubsection{Key Result: Escape from Spurious Minima}
\label{sec:minima-escape-result}

\textbf{The motivating Example}~\ref{example-fail} in
Section~\ref{sec-proofs} shows that the smoothed objective
$f_{\alpha,\beta}(Q,t)$ can have local minima that are not local
minima for $H(Q,t)$, and(!) that these local minima can converge to
non-critical points of $H(Q,t)$ as $\alpha,\beta \rightarrow \infty$.
At first this seems rather disappointing, but the next result says we
can escape these spurious minima. Lets look at this in a bit more
detail. First some notation -- we now use $x$ and $y$ for points in
$O(n)\times\R^n$ that is $x = (Q_x,t_x)$ and $y = (Q_y,t_y)$. We also
define $B(x,r)$ be the ball of radius $r$ centered at $x$.

\textbf{Then, briefly}, the result says that if we are at a spurious local
minimum of $f_{\alpha,\beta}$ in our otherwise smooth descent to a
local minimum of $H$, increasing $\alpha$ and $\beta$ to decrease
$E(\alpha,\beta)$ will shrink the basin of attraction of this local
minimum of the $f_{\alpha,\beta}$'s to create a small perturbation
that will decrease $f_{\alpha,\beta}$ by at least
$E(\alpha,\beta)$. Most succinctly, we can escape these local minima
by increasing $\alpha$ and $\beta$ and randomly pertubing the point we
are at.

\textbf{More precisely}, the result says that for any $\epsilon > 0$ and any $r > 0$, we
can choose $E(\alpha,\beta)$ big enough that for any spurious minima
$x$, at least $\epsilon$ away from the set of local minima of $H$, there
is a $y \in B(x,r)$, such that
$f_{\alpha,\beta}(y) < f_{\alpha,\beta}(x) - E(\alpha,\beta)$.

We provide two proofs of this escape lemma, the first is the shortest
and clearest. It leverages the key inequality with a compactness
argument to get the desired result. The second proof uses the somewhat
obscure \L ojasiewicz factorization lemma to get a global lower bound
of how fast the descent of $H$ is off of ($\epsilon$ away from) the
set of local minima. While there is still an unknown smallness of $E$
needed to get us the relation we want in Step three of this version of
the proof, the gain from this proof route is that we do not have to
pick a new upper bound for $E$ every new $r$.

\subsection{Computationally, It Works!}
\label{sec:computational-success}

The good news is that smoothing makes the numerics well behaved and in dimensions 2 and 3 our experiments produce results even better than our theory suggests, when an exact isometry relates the sets our smooth relaxation converges to global minimizers of EH! However this a sharp dropoff in this behavior in dimension 4 (unsurprisingly). Motivated by how our algorithm might be used in practice we also experimentally study how it behaves when the point sets come from random samples of some underlying set. The evidence suggests that sampling and matching behaves well, allowing us to use our discrete methods for continuous subset matching. The explanation of the details are given in Section \ref{sec:computation}.   

\subsection{Questions We Have not Answered}
\label{sec:questions}

More work exists to understand (in detail) the relation between the
geomtric regularity of our sets and performance of the matching based
on the discrete representations we get by random sampling those sets.

\section{Preliminaries}

\subsection{Previous Work}

The Euclidean Hausdorff (EH) Distance was first introduced in \cite{memoli2008gromov} by Memoli as a special case of the Gromov-Hausdorff (GH) distance. The GH attempts to measure the distance between two abstract metric spaces $X,Y$ by considering the infimum over all isometric embeddings over all  metric spaces $Z$.

The EH is then a very restricted version of this where $X,Y$ are compact sets in the plane, in which case the isometries are simply the Euclidean isometry group of classical geometry. That is, given two sets $A$ and $B$, we minimize the Hausdorff distance between $QA+t$ and $B$ over all orthogonal matricies $Q$ and all translations $t$. Although we do not make use of this fact here, it is interesting to note that when equipped with the EH distance the set of all compact subsets of the plane becomes a metric space in its own right, which was the original motivation for such definitions.

Image comparison using the Hausdorff distance was first introduced in \cite{HuttenlocherKR1993}. A closely related problem to the one considered here is the so called ``Point Registration Problem'' \cite{huang2021}. The set up is as follows, let $A \in \mathbb{R}^{M \times 3}, \, B \in \mathbb{R}^{N \times 3}$, which should be thought of as two point clouds with potentially different numbers of points. Then we seek to minimize

\begin{align}\label{icp}
	\argminn_{R \in SO(3),\, t \in \mathbb{R}^3} \sum_{k=1}^K ||x_k - (Ry_k + t)||^2_2
\end{align}

The key insight exploited by algorithms for solving \eqref{icp} is the following: instead of solving the joint optimization iterate between solving two simpler problems. Suppose instead of treating the points as sets we knew a correspondence between the points i.e. $x_i$ needs to be aligned with $y_j$, then the problem admits an easy solution, conversely if we know an rotation translation pair, we can find a correspondence \cite{huang2021}. This leads to algorithms that trade off between the two. Our work generalizes this in several directions

\begin{enumerate}
	\item We replace the Euclidean norm with the much more difficult Hausdorff distance
	\item We work with the full isometry group $O(n) \times \mathbb{R}^n$
	\item Our algorithm solves the joint problem directly, which means we do not assume point correspondences as known.
\end{enumerate}

This deserves a few remarks. The Hausdorff distance is not smooth, so we introduce a relaxation. However as our experiments in Section \ref{sec:computation} show in the dimensions of practical interest we frequently obtain global minimizers of the non smooth objective. The generalization to the full isometry group is much more mild than it appears, indeed, the orthogonal group has two connected components each of which is a copy of $SO(n)$. With this background in mind we discuss the details of our results.

\subsection{The Two-Parameter Smooth Relaxation}
\label{sec-prelim}
Throughout the paper, the finite sets $A$ and $B$ are fixed as we are interested in optimization over $\mathcal{M} = O(n) \times \mathbb{R}^n$. Based on the introduction, for $(Q,t)\in\mathcal M$, writing
\[D_{ij}(Q,t)=\|Qa_i+t-b_j\|^2.\]
To emphasis the variables $(Q,t)$, we then denote
\[H(Q,t) = \max\left\{
\max_{1\le i\le M}\min_{1\le j\le N}D_{ij}(Q,t), \max_{1\le j\le N}\min_{1\le i\le M}D_{ij}(Q,t) \right\}.\]
Thus, minimizing $H(Q,t)=d_H(QA+t,B)^2$ over $\mathcal M$ is an optimization problem with a continuous but generally nonsmooth objective.

We now apply the log-sum-exp approximation introduced in the Introduction to $H(Q,t)$.
Recall that, for $\gamma>0$ and $z\in\mathbb R^n$,
\begin{equation}\label{eq:lse-max-bound}
\max_k z_k \le \mathrm{LSE}_{\gamma}(z) \le \max_k z_k+\frac{\log d}{\gamma},
\end{equation}
and consequently,
\begin{equation}\label{eq:lse-min-bound}
\min_k z_k - \frac{\log d}{\gamma} \le -\mathrm{LSE}_{\gamma}(-z) \le \min_k z_k.
\end{equation}
We use $\beta$ for the inner minima and
$\alpha$ for the outer maximum. Denoting
\[u_i(Q,t)=\sum_{j=1}^N e^{-\beta D_{ij}(Q,t)},\ \ v_j(Q,t)=\sum_{i=1}^M e^{-\beta D_{ij}(Q,t)}\]
Then
\[\min_j D_{ij} \sim -\frac{1}{\beta}\log u_i,\ \ \min_{i} D_{ij} \sim -\frac{1}{\beta}\log v_j.\]
Applying the outer LSE, we define the smooth relaxation by 
\begin{equation}\label{eq:smooth-hausdorff}
f_{\alpha,\beta}(Q,t) = \frac1\alpha \log\left( \sum_{i=1}^M u_i(Q,t)^{-\alpha/\beta} + \sum_{j=1}^N v_j(Q,t)^{-\alpha/\beta} \right).
\end{equation}
Since $u_i$ and $v_j$ are smooth and positive, $f_{\alpha,\beta}$ is smooth on $\mathcal{M}$. When the parameters are fixed, we simply write $f=f_{\alpha,\beta}$.

\vspace{2mm}

\subsection{The Geometry of $\mathcal{M}$}
To understand the geometric structure of the tangent space $T_{(Q,t)} \mathcal{M}$ and the geodesics in $\mathcal{M}$, we give a brief description here. For more details, please see Chapters 3 and 7 in Boumal's book \cite{Boumal2023} or a dedicated discussion in \cite{DP2016}.

\vspace{1mm}

We equip $O(n)$ with the Riemannian metric induced by the Frobenius inner product \[\langle P,Q\rangle_F := \mathrm{tr}(P^\top Q).\] The tangent space at $Q\in O(n)$ is $T_Q O(n)=\{Q\Omega:\Omega^\top = -\Omega \}$. 
We then equip $\mathcal{M}$ with the corresponding product Riemannian metric, thus the tangent space at $(Q,t) \in \mathcal{M}$ is
\begin{equation}\label{eq:tan-space}
T_{(Q,t)}\mathcal{M} = \{(Q\Omega,v):\Omega^\top=-\Omega,\ v\in\mathbb R^n\}.
\end{equation}

To move along a tangent direction while preserving orthogonality, we employ the matrix exponential. Because for skew-symmetric matrix $\Omega$, it is valid that $Qe^{\Omega}\in O(n)$. Moreover, the curve $s\mapsto Qe^{s\Omega}$ is the geodesic starting from $Q$ with the initial velocity $Q\Omega$. 

Hence the exponential map on $\mathcal{M}$ is $\mathrm{exp}_{(Q,t)}(Q\Omega,v) = (Qe^\Omega,t+v)$. These facts provide a practical tool for computation as stated in Section \ref{sec:computation}, and motivate our proof in Appendix \ref{app:explicit-r}.

\section{Convergence and Stability}
\label{sec-proofs}
We first establish the boundedness and compactness properties of the smooth relaxation. 

\begin{lemma}\label{compact-sublevel} For fixed $\alpha,\beta>0$, we write $f=f_{\alpha,\beta}$. Then
\begin{itemize}
    \item[(1)] $f(Q, t)$ is bounded from below.
    \item[(2)] The sublevel set $\{x\in M: f(x)\le f(x_0)\}$ is compact for all initial value $x_0$.
\end{itemize}
\end{lemma}

For the coherence of the argument in this section, please find the full details of its proof in Appendix~\ref{app:compact-sublevel}.  The need for this lemma is motivated by the following theorem in \cite[Proposition 6.31]{Boumal2023}

\begin{lemma}\label{rtr-compact-convergence}
	 Let $x_0, x_1, \cdots$ be a sequence of iterates generated by the Riemannian Trust Region algorithm using the Hessian as our local model and truncated Conjugate Gradients as a sub-problem solver.  Then if the set (2) is compact the sequence of iterates has at least one accumulation point and any accumulation point of the sequence is a critical point of $f$.
\end{lemma}

\vspace{2mm}

We now show the global behavior as $\alpha,\beta\to\infty$. The key observation is that the approximation error can be bounded uniformly over $\mathcal M$. 
\begin{theorem}\label{thm}
For any sequence $\alpha_k,\,\beta_k \to\infty$, consider the sequence $\{x_k\}$ s.t. 
\begin{equation} \label{eq:assume} f_{\alpha_k, \beta_k}(x_k) - \inf_{\mathcal{M}}f_{\alpha_k,\beta_k}\xrightarrow{k\to\infty} 0. \end{equation}
Then $\{x_k\}$ is relatively compact, and every subsequential limit $\bar{x}$ satisfies
    \[ \bar{x}\in \argminn d_H(QA+t, B)^2.\]
\end{theorem}
\begin{corollary}
 In particular, we can apply \Cref{thm} as follows
 \begin{itemize}
  \item[(i)] If $x_k\in \arg\min_{\mathcal{M}} f_{\alpha_k,\beta_k}(x), $ then every subsequential limit of $\{x_k\}$ is a global minimizer of $d_H(QA+t,B)$.
    \item[(ii)] If $d_H(QA+t,B)$ has unique minimizer $x^*$, then every sequence satisfying the assumptions of \Cref{thm} converges to $x^*$.

\end{itemize}
    
\end{corollary}

\begin{proof}[Proof of \Cref{thm}]
\noindent\textbf{Step 1: (uniform bounds).} Let $x:=(Q,t)\in \mathcal{M}$ and  \[\epsilon_k:=\max\left\{\frac{\log \max\{M,N\}}{\beta_k},\frac{\log (M+N)}{\alpha_k}\right\},\] which goes to 0 as $k\to\infty$.  \eqref{eq:lse-min-bound} implies
\[\min_j D_{ij}-\frac{\log N}{\beta_k} \le -\frac{1}{\beta_k}\log u_i \le \min_j D_{ij}\]
and similarly,
\[\min_i D_{ij}-\frac{\log M}{\beta_k} \le -\frac{1}{\beta_k}\log v_j \le \min_i D_{ij}.\]
Taking the max over these $M+N$ components shows 
\[H-\frac{\log\max\{M,N\}}{\beta_k} \le \max\left\{ \max_i\left(-\frac{1}{\beta_k}\log u_i\right), \max_j\left(-\frac{1}{\beta_k}\log v_j\right) \right\} \le H.\]
Applying \eqref{eq:lse-max-bound} to the outer maximum proves
\begin{equation}\label{eq:bounds}
H(x)-\frac{\log \max\{M,N\}}{\beta_k} \le f_{\alpha_k,\beta_k}(x) \le H(x)+ \frac{\log (M+N)}{\alpha_k},
\end{equation}
i.e.\[|f_k(x)-H(x)|\le \epsilon_k,\ \ \forall\, x\in \mathcal{M}.\]

\vspace{2mm}

\noindent\textbf{Step 2: (passing the limit).} 
By Lemma \ref{compact-sublevel}, each $f_k$ has global minimum. 

For any fixed $\alpha, \beta$, by \textit{Step 1}, $H$ is also bounded from. And for any $c\in\R$,
\[\{x:H(x)\le c\} \subset \left\{x:f_{\alpha,\beta}(x)\le c+\frac{\log(M+N)}{\alpha}\right\},\]
thus each sublevel set of $H$ is also compact. Thus, $H$ has a global minimum.

\vspace{2mm}

We claim that for the sequence $\{x_k\}$ satisfied with \eqref{eq:assume}, it has at least one limit point. Indeed, let 
\[\delta_k := f_{\alpha_k, \beta_k}(x_k) - \inf_\mathcal{M}f_{\alpha_k,\beta_k} = f_{\alpha_k, \beta_k}(x_k) - \min_\mathcal{M}f_{\alpha_k,\beta_k},\]
then $\delta_k \ge 0$ and $\delta_k\to 0$ as $k\to \infty$.

\vspace{1mm}

(i) $\forall\, x^*\in \argminn H$, by Step 1,
\begin{align*}
    H(x_k) &\le f_k(x_k) + \epsilon_k \\[1mm]
    &= \min f_k + \delta_k + \epsilon_k\\[1mm]
    &\le f_k(x^*) + \delta_k + \epsilon_k\\[1mm]
    &\le \big(H(x^*) + \epsilon_k\big) + \delta_k + \epsilon_k \\[1mm]
    &=\min H + \delta_k + 2\epsilon_k,
\end{align*}
thus \[\limsup_{k\to\infty} H(x_k)\le \min H.\]
However, we know that 
\[H(x_k)\ge \min H,\ \ \forall\, k\in \N_+,\]
so it forces \[\lim_{k\to\infty} H(x_k) = \min H.\]
(ii) By (i), $\exists\,N\in\N_+$ s.t. for $k\ge N$, it is valid that 
\[H(x_k)\le \min H + 1,\]
i.e. \[\{x_k\}_{k\ge N} \subset \{x: H(x)\le \min H +1\},\]
RHS is compact. So the whole sequence $\{x_k\}$ has convergent subsequence.

\vspace{2mm}

Now for every convergent subsequence $\{x_{k_j}\}\subset \{x_k\}$, denoting 
\[x_{k_j} \xrightarrow{j\to\infty}\bar{x},\]
then $H(\bar{x}) = \lim_{j\to \infty} H(x_{k_j}) = \min H,$ i.e. $\bar x$ is a minimizer.
    
\end{proof}

A local optimization method generally provides only an approximate critical point. However, as \Cref{example-fail} shows, local minimizers of the smooth relaxations need not approach
local minimizers of $d_H(QA+t, B)^2$. Recall that we have denoted the error bound by
\begin{equation}\label{errorbound}
    E:=\max \left\{\dfrac{\log \max\{M,N\}}{\beta}, \dfrac{\log(M+N)}{\alpha}\right\}.
\end{equation}

We therefore examine whether the critical points separated from the true mimimizers admit nearby decreasing perturbations as follows.
\begin{proposition}[version 1]\label{nearby-min}
    Let $\mathcal{Z}$  be the set of local minimizers of $d_H(QA+t,B)^2$.  For arbitrary fixed $\epsilon>0$ and $r>0$, there exists $E_0 > 0 $ s.t. whenever $E<E_0$,  for every critical point $x$ of $f_{\alpha,\beta}$ that satisfies $\mathrm{dist}(x,\mathcal{Z})>\epsilon$,we can find a point $y\in\mathcal{M}$ with
    \[d(x,y)\le r,\ \ f_{\alpha,\beta}(y) \le f_{\alpha,\beta}(x) -E.\]
\end{proposition}

\begin{proof}
\textbf{Step 1: (compactness).}
We write $f:=f_{\alpha,\beta}$ unambiguously here. Since $x=(Q,t)$ is a critical point of $f$, we have $\frac{\partial f}{\partial t}=0$. As shown in Appendix~\ref{app:compact-sublevel},
\[\nabla_t f_{\alpha,\beta}(Q,t)
=2t+2\sum_{k,l}c_{kl}(Qa_k-b_l), \ \ 
c_{kl}\ge 0, \ \  \sum_{k,l}c_{kl}=1.\]
Thus, at any critical point $x=(Q,t)$,
\[t=\sum_{k,l}c_{kl}(b_l-Qa_k).\]
Recall that $0\le c_{kl}\le 1$ and $\sum_{k,l} c_{kl} = 1$. Consequently,
\[\|t\|\le \max_i\|a_i\|+\max_j\|b_j\|.\]
Since $O(n)$ is compact, all critical points of $f$ lie in a common compact subset $K\subset\mathcal M$.

Let 
\[K_\epsilon :=\{x\in K:\mathrm{dist}(x,\mathcal Z)\ge\epsilon\},\]
which is also compact. WLOG, we assume that $K_\epsilon \ne \emptyset$. 

We still use the notation $H\big((Q,t)\big):=d_H(QA+t,B)^2$. For each $x\in K_\epsilon$, choose a neighborhood $U_x\subset B(x,r/2)$. Note that $x\notin\mathcal Z$, therefore $U_x$ contains a point $y_x$ satisfying $H(y_x)<H(x)$. Denote
\[\delta_x:=\frac{H(x)-H(y_x)}{3}>0,\]
by the continuity at $x$, there is a smaller open neighborhood $V_x\subset U_x$ of $x$ s.t. $|H(z)-H(x)|<\delta_x$ for all $z\in V_x$. Thus
\[ H(z)-H(y_x)\ge 2\delta_x,
    \ \ \forall\,z\in V_x.\]

\medskip
\noindent\textbf{Step 2: (a uniform selection).} The family $\{V_x\}_{x\in K_\epsilon}$ is an open cover of $K_\epsilon$. By compactness, it has a finite subcover:
\[K_\epsilon \subset \bigcup_{i=1}^{m} V_{x_i}.\]
Writing $\delta_i := \delta_{x_i}$, choose
\[\delta:=\min_{1\le i\le m}\delta_i>0\  \text{ and }\   E_0:=\frac{2\delta}{3},\]
by \Cref{eq:bounds},
\[ f(p)-f(q)\le H(p)-H(q)+ 2E,\ \ \forall\,p,q\in\mathcal M.\]
Suppose now that $E<E_0$, for every $z\in K_\epsilon$, there exists at least one $i\in\{1,\ldots,m\}$ s.t.
\[f(y_{x_i})-f(z) \le H(y_{x_i})-H(z)+ 2E \le -2\delta_i+ 2E \le -2\delta + 2E \le -E.\]
Moreover, both $z$ and $y_{x_i}$ belong to
$U_{x_i}\subset B(x_i,r/2)$, thus
\[d(z,y_{x_i}) \le r, \]
i.e. $y_{x_i}$ is an admissible perturbation of $z$.
\end{proof}
\begin{remark}
    This is compatible with $x$ being a local minimizer of $f_{\alpha,\beta}$, since $y$ may lie outside a neighborhood on which $x$ is minimizing. Such neighborhood may shrink as $\alpha,\beta$ vary, whereas $r>0$ is prescribed before the parameters are chosen.
\end{remark}

\vspace{2mm}

For convenience, we introduce the following auxiliary metric
\[d_1\big((Q,t), (P,s)\big) = \|Q-P\|_F + \|t-s\|\]
on $\mathcal{M}$. The following proposition strengthens \Cref{nearby-min} by specifying a perturbation radius that tends to 0 with the approximation error. 
\begin{proposition}[version 2]\label{nearby-min-new}
    Let $\mathcal{Z}$  be the set of local minimizers of $d_H(QA+t,B)^2$.  For arbitrary fixed $\epsilon>0$, there exists $E_0 = E_0(A,B,\epsilon) >0 $ s.t. whenever $E<E_0$,  for every critical point $x$ of $f_{\alpha,\beta}$ that satisfies $\mathrm{dist}(x,\mathcal{Z})>\epsilon$, we can find a point $y\in\mathcal{M}$ with
    \[d_1(x,y)\le \frac{1}{\log(1/E)},\ \ f_{\alpha,\beta}(y) \le f_{\alpha,\beta}(x) -E.\]
\end{proposition}

The proof uses a subanalytic \L ojasiewicz inequality to bound the descent from below by a power of the radius. A logarithmic radius then makes this descent dominate the approximation error without requiring knowledge of the power. The full proof is given in Appendix~\ref{app:explicit-r}.

\subsubsection*{1-D Examples} The following one-dimensional examples conclude this section by illustrating how smoothing affects critical points and local minimizers.

We start with an example in which $A$ and $B$ have different sizes and the minimizer of $d_H$ remains a critical point of the smooth approximation.
\begin{example}
   Let $A=\{0\},\ B=\{0,1,2\}$. The choice of $Q$ has no effect, WLOG, choose $Q=\mathrm{id}$. Then
   \[d_H(QA+t,B)^2=\max\{t^2,(t-1)^2, (t-2)^2\} = \begin{cases}
        t^2,&t\ge1\\ (t-2)^2,  &t<1
    \end{cases},\]
    the unique minimizing translation is $t=1$, and the minimum is $1$. 
    
Now consider the smooth relaxation. In our notation,
\[D_{1j}=(t-j+1)^2,\ \ u_1=e^{-\beta t^2 } + e^{-\beta(t-1)^2} + e^{-\beta(t-2)^2},\ \ v_j=e^{-\beta(t-j+1)^2},\ \ j=1,2,3.\]
Therefore,
\[f(Q,t)= \frac{1}{\alpha}\log\left ( u_1^{-\alpha/\beta} + e^{\alpha t^2} + e^{\alpha (t-1)^2} + e^{\alpha (t-2)^2}\right)=:\frac{1}{\alpha}\log F(t).\]
A straight-forward differentiation gives
\begin{align*}
    \frac{\D f}{\D t}\Bigg|_{t=1} &= \frac{1}{\alpha} \frac{1}{F(1)} \Bigg(\frac{\alpha}{\beta}u_1^{-\frac\alpha\beta-1}\big(e^{-\beta t^2} 2 \beta t+e^{-\beta(t-1)^2}2 \beta (t-1)+ e^{-\beta(t-2)^2}2\beta (t-2)\big)\\
    &\qquad\qquad \qquad\qquad \qquad +e^{\alpha t^2}2\alpha t+e^{\alpha(t-1)^2}2\alpha(t-1)+ e^{\alpha(t-2)^2}2\alpha (t-2)\Bigg)\Bigg|_{t=1}\\&
    =0, 
\end{align*}
i.e. $(Q,t)=(\mathrm{id}, 1)$ is a critical point of $f$. Thus, in this example, the minimizer of $d_H$ is preserved as a critical point under smoothing.
\end{example}

\begin{example}\label{example2}
    Let $A=\{0\}, B=\{0,1,3\}$. Again WLOG, we select $Q = \mathrm{id}$. And
\[d_H(QA+t,B)^2=\max\{t^2,(t-1)^2, (t-3)^2\} = \begin{cases}
        t^2,&t\ge 3/2\\ (t-3)^2,  &t<3/2
    \end{cases},\]
the unique true minimizing translation is $t^*=3/2$ with $\min_t d_H(A+t, B)^2 = 9/4$.

For the smooth relaxation, the corresponding arguments change to
\[D_{1j}=(t-b_j)^2,\ \ u_1=e^{-\beta t^2 } + e^{-\beta(t-1)^2} + e^{-\beta(t-3)^2},\ \ v_j=e^{-\beta(t-b_j)^2}.\ \ \]
We still denote that
\[f(Q,t)= \frac{1}{\alpha}\log\left ( u_1^{-\alpha/\beta} + e^{\alpha t^2} + e^{\alpha (t-1)^2} + e^{\alpha (t-3)^2}\right):= \frac{1}{\alpha}\log F(t).\]
Evaluating the first derivative at $3/2$ gives
\begin{align*}
    \frac{\D f}{\D t}\Bigg|_{t=\frac32} &= \frac{1}{\alpha} \frac{1}{F(3/2)} \Bigg(\frac{\alpha}{\beta}u_1^{-\frac\alpha\beta-1}\big(e^{-\beta t^2}2\beta t+e^{-\beta(t-1)^2}2\beta (t-1)+ e^{-\beta(t-3)^2}2\beta (t-3)\big)\\
    &\qquad\qquad \qquad\qquad \qquad +e^{\alpha t^2}2\alpha t+e^{\alpha(t-1)^2}2\alpha (t-1)+ e^{\alpha(t-3)^2}2\alpha (t-3)\Bigg)\Bigg|_{t=\frac32}\\
    &=\frac{1}{\alpha}\frac{1}{F(3/2)}\left(\frac{\alpha}{\beta} (2 e^{-9\beta/4}+e^{-\beta/4})^{-\frac{\alpha}{\beta}-1} \beta e^{-\beta/4} + \alpha e^{\alpha/4}\right)\\[2mm]
    &>0.
\end{align*}
Hence the exact minimizing translation $t=3/2$ is not a stationary point of any of these smooth approximations.

Nevertheless, Appendix~\ref{app:example2}shows that the function $t\mapsto f_{\alpha,\beta}(\mathrm{id},t)$ has exactly one critical point $t_{\alpha,\beta}\in(1,3/2)$, which is its unique global minimizer. As an application of \Cref{thm}, 
\[t_{\alpha,\beta}\to\frac32\ \ \text{as }\alpha,\beta\to\infty.\]
It is also a good approximation.
\end{example}

\begin{example}\label{example-fail}
Let $A=B=\{0,1,\ldots,m\}$, where $m\ge2$, and fix $\rho:= \frac{\alpha}{\beta}>0$ with
\[m>\frac{2^\rho(\rho+1)^{\rho+1}}{\rho^\rho}.\]
For all sufficiently large $\beta$, the smooth relaxation $f_{\rho\beta,\beta}$ has a local minimizer $(\mathrm{id},t_\beta)$ with $t_\beta\to1/2$ as $\beta\to\infty$. However, $(\mathrm{id},1/2)$ is not
a local minimizer of $d_H$.

\medskip
\noindent \textbf{Step 1: (the minimizer of $d_H$).} We work on the component $Q=\mathrm{id}$, and comsider $t\ge 0$. 

$d_H(A+t, B)=t$, so the true minimizer is unique and it is $(\mathrm{id}, 0)$.

\medskip 
\noindent \textbf{Step 2: (the smoothly relaxed problem).} Consider $\frac{\alpha}{\beta}=\rho >0.$
\[D_{ij}=(i+t-j)^2,\ \ u_i={\sum_j e^{-\beta(i+t-j)^2}} ,\ \ v_j = {\sum_i e^{-\beta(i+t-j)^2}},\ \ f(Q,t)=\frac{1}{\alpha}\log\left( \sum_{i} \frac{1}{u_i^\rho} + \sum_{j} \frac{1}{v_j^\rho}\right),\]
adjust the index, then
\begin{align*}
    \alpha f(Q,t) &= \log\left(\sum_i \frac{1}{(\sum_j e^{-\beta (i+t-j)^2})^\rho} + \frac{1}{(\sum_j e^{-\beta (-i+t+j)^2})^\rho} \right) = \log\left( 2\sum_i \frac{1}{u_i^\rho}\right).
\end{align*}

\[\frac{\D f}{\D t} =2 \frac{\sum_i\big( u_i^{-\rho-1} \sum_j(i+t-j)e^{-\beta(i+t-j)^2}\big)}{\sum_i u_i^{-\rho}}\]

Comparing \[\frac{e^{-\beta(t-k)^2}}{e^{-\beta t^2}} = e^{-\beta(k^2-2kt)},\ \ k=-2m,\cdots,2m.\]
consider $t\gtrsim 1/2$, 
except $k=0,1$, everyone else will make the ratio converge to 0 as $\beta\to \infty$. so in the numerator, the main terms here are $e^{-\beta(t-1)^2}$ and $e^{-\beta t^2}$, whose ratio leads to
\[\frac{e^{-\beta(t-1)^2}}{e^{-\beta t^2}} = e^{-\beta(1-2t)} =:c \ \ \Longrightarrow \  \ t=\frac{\beta + \log c}{2\beta}. \ \ (c>1.)\]
At this value of $t$, we have the asymptotic estimate of $u_i$ as follows
\[u_i=\begin{cases}
e^{-\beta t^2}\big(1+c+\text{tail}_{i,\beta}(c)\big),&1\le i\le m,\\
e^{-\beta t^2}\big(1+\text{tail}_{m+1,\beta}(c)\big),&i=m+1.
\end{cases},\]
where $|\text{tail}_{i,\beta}|\le C(K)\,e^{-\beta}$ on each compact set $K$. As $\beta\to \infty$, 
\[e^{\beta t^2}u_i\to\begin{cases}1+c & 1\le i\le m\\
1 &i=m+1
\end{cases},\ \ e^{\beta t^2}\sum_{j}(i+t-j)e^{-\beta(i+t-j)^2} \to
\begin{cases}
     \frac{1}{2}-\frac{c}{2} &1\le i\le m\\
     \frac{1}{2} &i=m+1
\end{cases}.\]

Therefore, 
\begin{align*}
    \frac{\D f}{\D t}\Bigg|_{t=\frac{\beta + \log c}{2\beta}} &=   2 \frac{\sum_i\big( u_i^{-\rho-1} \sum_j(i+t-j)e^{-\beta(i+t-j)^2}\big)}{\sum_i u_i^{-\rho}}\\[1mm]
    &= 2 \frac{\sum_i\big( (e^{\beta t^2}u_i)^{-\rho-1} \cdot e^{\beta t^2}\sum_j(i+t-j)e^{-\beta(i+t-j)^2}\big)}{\sum_i (e^{\beta t^2}u_i)^{-\rho}}\\[1mm]
    &\xrightarrow{\beta\to\infty} 2\frac{m(1+c)^{(-1-\rho)}\left(\frac{1}{2}-\frac{c}{2}\right) + \frac{1}{2}}{m(1+c)^{-\rho} + 1}\\[1mm]
    &= \frac{m(1-c) + (1+c)^{\rho +1}}{m(1+c)+(1+c)^{\rho+1}.}
\end{align*}

We now fosuc on the numerator. Since
$\displaystyle \min_{c>1}\frac{(1+c)^{\rho+1}}{c-1} = \frac{2^\rho(\rho+1)^{\rho+1}}{\rho^\rho} < m,$ there exists $1< c_- < c_+$ s.t.
\[(1+c_-)^{\rho+1}<m(c_--1),\ \ (1+c_+)^{\rho+1}>m(c_+-1),\]
which implies 
\[\frac{\D f_{\rho\beta,\beta}}{\D t} \Bigg|_{t=\frac12+\frac{\log c_-}{2\beta}}<0,\ \ \frac{\D f_{\rho\beta,\beta}}{\D t} \Bigg|_{t=\frac12+\frac{\log c_+}{2\beta}}>0. \]

By the Mean Value Theorem, $f_{\rho\beta,\beta}(\mathrm{id},t)$
attains its minimum at some $t_\beta \in \left(
\frac{1}{2}+\frac{\log c_-}{2\beta},
\frac{1}{2}+\frac{\log c_+}{2\beta}
\right)$. Consequently,  as $\beta\to\infty$, $t_\beta\to1/2$, which is not a local minimizer of $H$.

This example highlights the interaction between the smoothing ratio and the geometry of the sets: for every fixed $\rho>0$, the failure occurs for sufficiently large $m$, so no fixed ratio guarantees preservation of local minimizers uniformly over all finite point sets.



\end{example}

\section{Algorithm and Computational demonstration}
\label{sec:computation}

Lemma \ref{compact-sublevel} establishes that the sublevel sets of the smooth relaxation $f_{\alpha,\beta}$ are compact for any $x_0$.
Lemma \ref{rtr-compact-convergence}  shows that this is sufficient for the sequence of iterates generated by the Riemannian Trust Region (RTR) method, with truncated Conjugate Gradient (tCG) to have at least one accumulation point, and that any such accumulation point is a critical point of $f_{\alpha,\beta}$. We refer the reader to Chapter 6 of \cite{Boumal2023} for an excellent coverage of both these algorithms and their convergence properties. 

We can combine these convergence guarantees with Proposition \ref{nearby-min} to justify a practical minded (and as we shall see surprisingly accurate) algorithm. Simply put, run the RTR algorithm to generate a candidate critical point $x_0$, randomly sample a perturbations in a ball around $x_0$, and accept one that leads to a decrease in the function value. If we find such a point we rerun RTR hoping to converge to a better critical point. We terminate when we find a point that cannot be improved upon or when a maximum trial count has been met. 

On the Euclidean factor sampling and perturbing is straightforward, sample a direction on the unit sphere and step by $r$ times that direction. For the orthogonal factor we retreat to the tangent space, where we can sample a direction in the same way as Euclidean space,  and then use the matrix exponential to get a perturbation back on the manifold.

\begin{algorithm}
\caption{RTR Optimization with Random Sampling Minima Escape}\label{alg:cap}
\begin{algorithmic}
\Procedure{approx$d_{EH}$}{}
\Require 
\Statex $A \in \mathbb{R}^{m,k}, B \in \mathbb{R}^{n,k}$ $\alpha,\beta \geq 0$
\Statex SkewRadius  $\geq 0$,  EucRadius  $\geq 0$
\Statex Samples $\geq 0$, Trials $\geq 1$
\Statex $x_0 \in O(n) \times \mathbb{R}^n$
\Statex AnyFound $\gets$   False
\For{$j=1, \cdots$, Trials}
    \State $Q,t,c^* \gets \Call{RTR-OPT}{f_{\alpha,\beta},A,B,x_0}$ \Comment{ $c^*$ is the objective evaluated at the minimizer.}
    \For{$i=1, \cdots, $ Samples}
        \State $S \gets \Call{Sample-Skew}{\text{SkewRadius}}$ 
        \State $p \gets \Call{Sample-Ball}{\text{EucRadius}}$ 
        \State $\overline{Q} \gets Qe^S$
        \State $\overline{t} \gets t + p$
        \If{$f_{\alpha,\beta}(\overline{Q},\overline{t}) < c^*$}
            \State $x_0 \gets (\overline{Q}, \overline{t})$
            \State AnyFound $\gets $ True
            \State \textbf{break}
        \EndIf
    \EndFor
    \If {$\neg \text{AnyFound}$} \Comment{We did not improve so return}
    	\State \Return $(Q,t)$ 
    \EndIf
\EndFor
\EndProcedure
\end{algorithmic}
\end{algorithm}

The code for APPROX$d_{EH}$ is available at  \url{https://github.com/bcecil2/smooth-deh}. We use the Riemannian-Trust-Regions solver supplied by Pymanopt \cite{pymanopt}, which provides numerous Riemannian optimization algorithms and integrates seamlessly with auto-differentiation libraries for computing gradients and Hessians. For simplicity our implementation and experiments only consider optimization over $SO(n)$. The extension to $O(n)$ is trivial since it is made up of two copies of $SO(n)$.

\subsection{Probabilistic Results for the Exact Isometry Case}

In order to empirically evaluate this algorithm we conduct the following experiment. 
\begin{enumerate}
    \item Sample $A \in \mathbb{R}^{n\times d}$ with normally distributed entries
    \item Sample $Q$ uniformly according to the Haar measure on $SO(n)$
    \item Sample $t$ with normally distributed entires
    \item Set $B = AQ + t$ and run approx$-d_{EH}$
\end{enumerate}
Given this set up we know the exact minimizer $(Q^*,t^*)$ and that $d_{EH}$ can obtain its global minimum of zero. We can repeat this process a fixed number of times and for a given $\epsilon > 0$ record how many times the solution to the relaxation $(Q,t)$ is within $\epsilon$ of the true solution as measured in the Frobenius norm. We can also record how many times we obtain $d_{EH} < \epsilon$.

Remarkably in dimensions 2 and 3 our randomized algorithm consistently finds solutions to the relaxation that are in fact global solutions to $d_{EH}$ for this problem. We record the results in the following table. In all the experiements, the number of points $n = 50$ and we run 1000 trials with $\epsilon = 10^{-6}$. For the sampling procedure we set SkewRadius$=5$ and EucRadius$=0.1$. We also found that centering $A$ at the origin is essential for obtaining good convergence results.

\begin{table}[ht]
    \centering
    \begin{tabular}{|c|c|c|c|c|}
        \hline
        $n$ & $d_{EH} < \varepsilon$ 
            & $\|Q^* - Q\| < \varepsilon$
            & $\|t^* - t\| < \varepsilon$
            & Both Less \\
        \hline
        2 &  95.2\% & 96.2\% &  96.2\% & 96.2\% \\
        \hline
        3 & 81.1\% & 83.8\% &  83.8\% & 83.8\% \\
        \hline
        4 & 5.5\% & 5.9\% & 5.9\% &  5.9\%\\
        \hline
    \end{tabular}
    \caption{Approximation results for different dimensions.}
    \label{tab:approx_results}
\end{table}

Notice the sharp drop off in dimension 4. While a theoretical explanation of this phenomena is lacking some simple observations makes this feel unsurprising. In dimension two the orthogonal group is simply two copies of the circle, which is abelian and has constant positive curvature. It turns out that $SO(3)$ also has constant positive sectional curvature \cite{milnorgroupcurvatures}. However this phenomena stops in dimension 4 and the parameters also begin to grow (quadratically in the dimension) likely leading to our inability to find global minimizers of the unsmoothed objective.

\subsection{Sampling Effects}

Our algorithm works on finite sets of points. Anyone interested in applying it to say, a surface, would have to sample it before running the algorithm. With this in mind it is natural to ask how the solution our algorithm produces depends on the sampling. We propose the following experiment to shine some light on this question.
Take a black and white image and transform it into a set of points by thresholding, and normalizing to lie in the box $[-1,1]^2$.

\begin{figure}[h]
\includegraphics[scale=0.6]{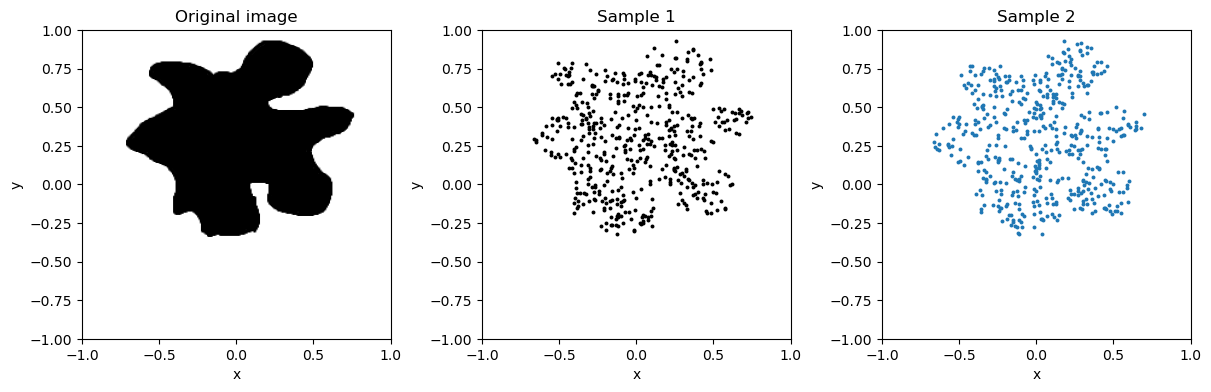}
\caption{A grayscale image and two uniform samples from it.}
\end{figure}

With this data and sampling scheme we explore how robust our algorithm is to sampling effects with the following experiment.

\begin{enumerate}
    \item Fix a rotation and translation $Q,t$
    \item Take two samples $S_1,S_2$ with an equal number of points from the image.
    \item produce $Q_1, t_1 = \text{approx}d_{EH}(S_1, S_1Q + t)$ and $Q_2, t_2 = \text{approx}d_{EH}(S_2, S_2Q + t)$
    \item measure $||Q_1 - Q_2||$ and $||t_1 - t_2||$ and the $d_{EH}$ for each solution
\end{enumerate}

If we repeat this process many times we can then look at the average of these quantities. It is also relevant to see how these averages scale as we increase the sizes of the underlying sample. Ideally, we would like the distance between the solutions to be small for each sample and we would also like the averages to stabilize as we increase the number of samples.

We conducted this experiment with 50 trials of sample pairs and increased the size of the sample by 50 points each time from 100 up to 1000 sample points (only 5\% of the total number of points).

\begin{figure}[h]
\includegraphics[scale=0.4]{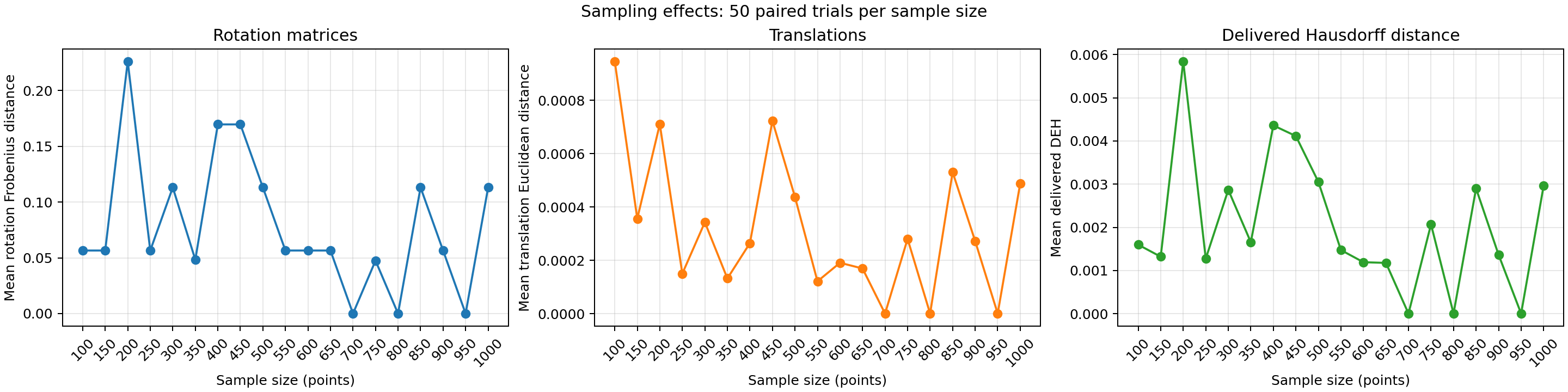}
\caption{Average difference in solutions when solving an isometry problem on two samples from the same underlying set.}
\label{fig:sample-comp}
\end{figure}

From Fig. \ref{fig:sample-comp} we glean the following information

\begin{enumerate}
	\item The distance between solutions is small.
	\item We do a better job discovering the optimal translation.
	\item Even in this regime we sometimes recover exact minimizers in all 50 trials.
	\item The averages do not clearly stabilize as the number of points grows.
\end{enumerate}

Point 4 is likely caused by the fact that the Hausdorff distance is controlled by outliers, i.e. some samples contain points along the boundary that are particularly challenging to align. We also note that at a sample size of 1000 we are only sampling 5\% of the total number of points, which is evidence that our algorithm is robust even when seriously undersampling the shape of interest.

We conduct a similar experiment in the 3D case, where we simply use a point cloud of normally distributed points to sample from. As the computations become more expensive in higher dimensions we only run 25 trials and have a coarser partition of point cloud sizes.

\begin{figure}[h]
	\includegraphics[scale=0.4]{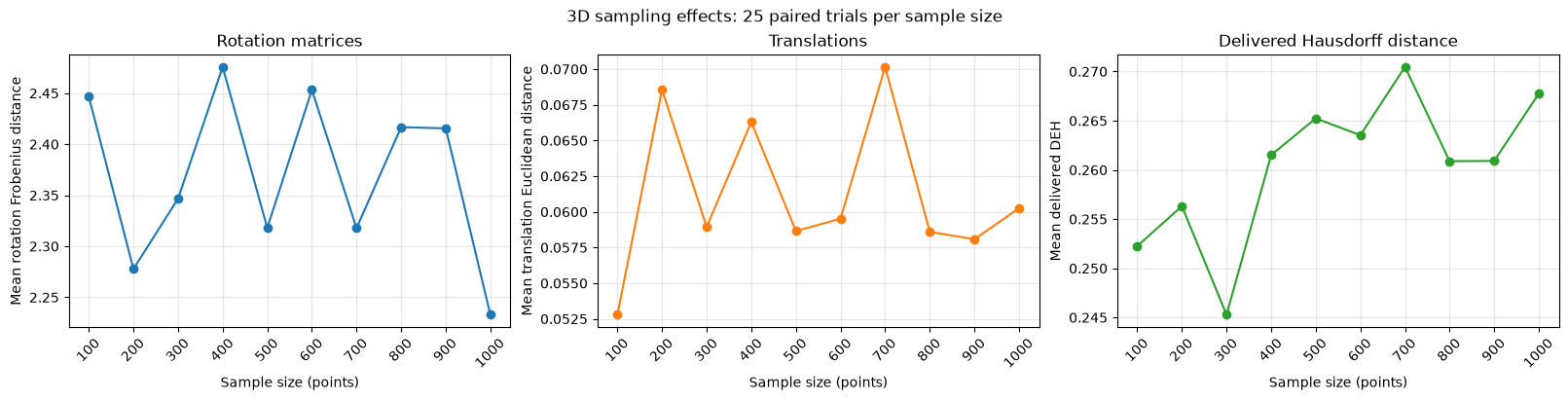}
	\caption{Sampling effects in solutions for 3D.}
	\label{fig:3d-sample}
\end{figure}

We can see that much like in our exact isometry tests the results degrade in dimension 3. We no longer recover exact minimizers, and the distance between solutions is larger.

\begin{figure}[h]
\includegraphics[scale=0.5]{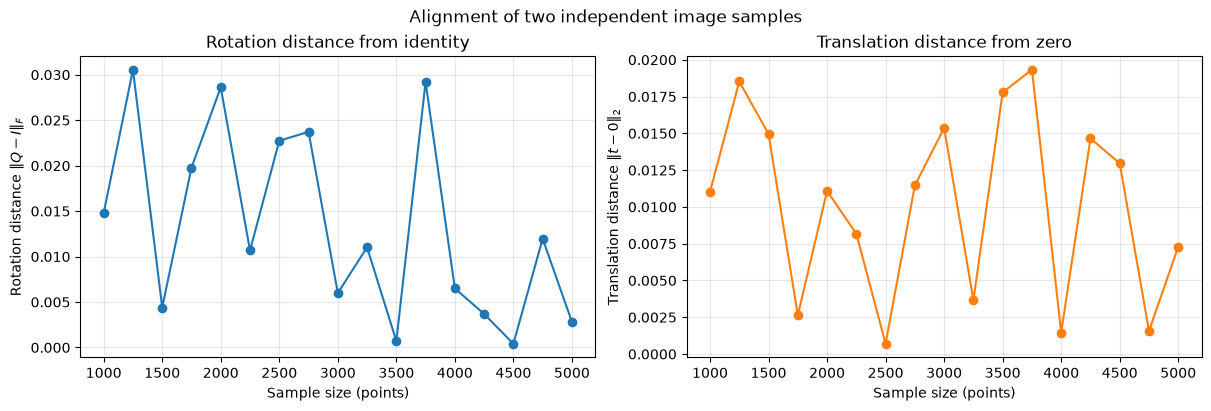}
\caption{Aligning two sets sampled from the same space.}
\label{fig:align-samples}
\end{figure}

In a similar vein one can ask what happens if we take two samples and find their approximate distance without applying any translation. One would hope that as the sample size approaches the size of the underlying set we converge to the identity rotation and zero translation because eventually we are sampling the exact same set. Figure \ref{fig:align-samples} measures the deviation from these expected solutions

 Here we have increased the number of points up to 20\% of the total and we do not run multiple trials per experiment. Interestingly we do a better job of identifying the correct rotation and a worse job at identifying the translations in this setup, although both values remain small. This is likely because when the two sets are nearly identical we get much weaker gradients, making the space harder to search. 
 
\begin{figure}[h]
	\includegraphics[scale=0.5]{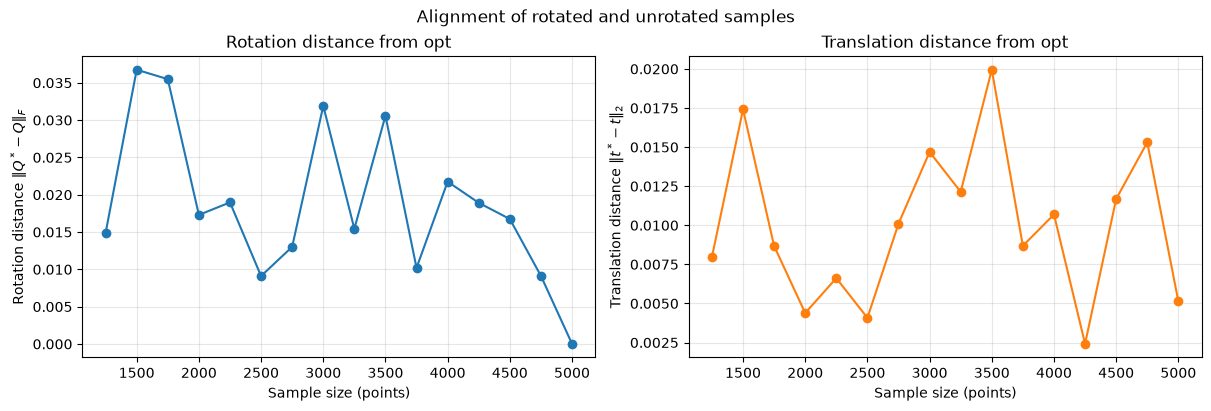}
	\caption{Aligning samples from an isometric copy of a space with the original space.}
	\label{fig:iso-align}
\end{figure}

 Finally, given a set of points $X$ one can also apply a fixed rotation and translation $(Q,t)$ to get an isometric copy of $X$, call it $X'$. Then we can run the optimizer on a sample from $X$ and from $X'$. As the size of the samples grow, the solution should converge to $(Q,t)$. Fig \ref{fig:iso-align} shows the results of this convergence as the sample size grows to 5000 as in the previous experiment.
 
The results are similar as in the previous experiment, errors remain small but noisy.

\section{Future Work}
A natural extension of this work is coming up with an analysis that explains the empirical observations regarding the convergence to global minimizers in low dimensions. Ideally one would be able to give guarantees on the convergence or and more precisely relate the optimizer of the relaxation to the non-smooth problem. It also seems natural to study this problem under more restricted classes of sets of points. For instance if one of the point sets has a large number of symmetries, this should lead to many equivalent minimizers,  conversely we expect shapes with very few symmetries to have a more well behaved optimization landscape.

Another direction is generalization. Recall that the Hausdorff distance itself uses the Euclidean norm. This could be replaced with a $p$-norm, in particular the $L^1$ norm often has interesting properties (e.g. sparseness), at the cost of increasing the non-smoothness of the problem.

\newpage

\appendix

\section{Supplementary proofs and calculations}

\subsection{Proof of Lemma \ref{compact-sublevel}}
\label{app:compact-sublevel}

We prove Lemma \ref{compact-sublevel} by first obtaining a lower
bound for $f_{\alpha,\beta}$ and then showing that it grows uniformly in $Q$ as the translation tends to infinity.

\begin{proof}[Proof of Lemma \ref{compact-sublevel}]
\textbf{Step 1: (boundedness from below).} Consider $f$ as a function of $D_{kl}$. For every $k=1,\ldots,M,$ and $l=1, \ldots, N$,
\begin{align*}
 \frac{\D f}{\D D_{kl}} &= \frac{1}{\sum_i u_i^{-\alpha/\beta} + \sum_j v_j ^{-\alpha/\beta}}\left( u_k^{-{\alpha}/{\beta}-1} \, e^{-\beta D_{kl}} +  v_l^{-{\alpha}/{\beta}-1} \, e^{-\beta D_{kl}} \right)>0,
\end{align*}

i.e. $f$ is increasing in each entry $D_{kl}$, thus
\[f(D_{11},D_{12},\ldots, D_{MN})\ge f(0,0,\ldots, 0)=\frac{1}{\alpha}\log \left(MN^{-\alpha/\beta} + NM^{-\alpha/\beta}\right). \]
\medskip
\noindent\textbf{Step 2: (coercivity).} We just need to show that $f$ is coercive. Since $Q\in O(n)$ is bounded, $\|x\|\to \infty$ implies $|t| \to \infty$. Consequently, we will show $f(Q,t)\to \infty$ as $|t|\to \infty$.

\medskip
\noindent\textit{Step 2.1:} By Step 1 above, denoting $c_{kl}=\frac{\D f}{\D D_{kl}}$ and noting that \begin{align*}\sum_{k,l}c_{kl} 
 &= \sum_{k,l} \frac{1}{\sum_i u_i^{-\alpha/\beta} + \sum_j v_j ^{-\alpha/\beta}}\left( u_k^{-{\alpha}/{\beta}-1} \, e^{-\beta D_{kl}} +  v_l^{-{\alpha}/{\beta}-1} \, e^{-\beta D_{kl}} \right)\\[1.5mm]
&= \frac{1}{\sum_i u_i^{-\alpha/\beta} + \sum_j v_j ^{-\alpha/\beta}}\left(\sum_k u_k^{-{\alpha}/{\beta}-1} \sum_l e^{-\beta D_{kl}} +  \sum_l v_l^{-{\alpha}/{\beta}-1} \sum_k e^{-\beta D_{kl}} \right)\\[1.5mm]
&= \frac{1}{\sum_i u_i^{-\alpha/\beta} + \sum_j v_j ^{-\alpha/\beta}}\left(\sum_k u_k^{-{\alpha}/{\beta}-1} \,u_k +  \sum_l v_l^{-{\alpha}/\beta-1}\, v_l \right)\\[1.5mm]
&= 1.
\end{align*}
Thus, we obtain 
\begin{equation}\label{eq:dfdt}
    \frac{\partial f}{\partial t}  = \sum_{k,l} \frac{\D f}{\D D_{kl}} \,\frac{\partial D_{kl}}{\partial t}= \sum_{k,l} c_{kl}\,2(Qa_k+t-b_l) =2t + 2\sum_{k,l} c_{kl}(Qa_k-b_l),
\end{equation}
Therefore, with $C:=\displaystyle  2\big( \max_k \|a_k\| + \max_l \|b_l\| \big)$, we have 
\begin{equation}\label{eq}\left\|\frac{\partial f}{\partial t}-2t\right\|\le C,\ \ \forall\, t\in \R^n.\end{equation}

\medskip
\noindent \textit{Step 2.2: } For every $t$, consider the straight path $0\to r\mathbf{t}=t$, where $\mathbf{t}$ has unit length and the same direction as $t$. Then for any fixed $Q$,
\begin{align*}
    f(Q,t) - f(Q,0) &= f(Q, r\mathbf{t}) - f(Q,0)\\[1.5mm]
    &=\int_0^r \left\langle\frac{\partial f}{\partial t} (Q,s\mathbf{t}),\,\mathbf{t}\right\rangle\, ds\\[1.5mm]
    &\ge \int_0^r \langle2s\mathbf{t},\mathbf{t}\rangle -C\,ds\\[1.5mm]
    &=r^2 -Cr,
\end{align*}
the third inequality here is because, by \eqref{eq}, for any unit vector, in particular $\mathbf{t}$, 
\[-C\le \left\langle \frac{\partial f}{\partial t} - 2s\mathbf{t},\mathbf{t}\right\rangle\le C\ \ \Longrightarrow\ \ -C+\langle2s\mathbf{t},\mathbf{t}\rangle\le \left\langle \frac{\partial f}{\partial t},\mathbf{t}\right\rangle\le C+\langle2s\mathbf{t},\mathbf{t}\rangle .\]
By Step 1, it follows that
\[f(Q,t)\ge \frac{1}{\alpha} \log \left(MN^{-\alpha/\beta} + NM^{-\alpha/\beta}\right) +\|t\|^2-2C\|t\|,\]
which shows that $f(Q,t)\to+\infty$ as $\|t\|\to\infty$, uniformly in $Q\in O(n)$. The coercivity is proved.

\end{proof}

\subsection{Subanalyticity and proof of Proposition \ref{nearby-min-new}}
\label{app:explicit-r}

Here we recall some facts of subanalyticity and the corresponding form of the famous \L ojasiewicz inequality, which will be used to obtain the explicit choice of perturbation radius in Proposition \ref{nearby-min-new}.

\begin{definition}[subanalyticity \cite{BolteDL2006}]\label{def:subanalytic}
\noindent (1) A subset $A$ of $\R^n$ is called \textit{semianalytic} if each point of $\R^n$ admits a neighborhood $V$ for which $A\cap V$ assumes the following
form: \[ \bigcup_{i=1}^p \bigcap_{j=1}^q \{x\in V: f_{ij}(x) =0,\ g_{ij}(x)>0\},\]
where the functions $f_{ij},\, g_{ij}: V \to \R$ are real-analytic for all $1 \le  i \le p,\ 1 \le j \le q$.

\noindent (2) The set $A$ is called \textit{subanalytic} if each point of $\R^n$ admits a neighborhood $V$ such that
\[A \cap V = \{x\in \R^n: \exists\, y\in \R^m,\ (x,y)\in B\},\]
where $B$ is a bounded semianalytic subset of $\R^n\times \R^m$ for some $m\ge 1$.

\noindent (3)  Given $n \in \N_+$, a function $f:\R^n \to \R\cup \{\pm \infty\}$ is called \textit{subanalytic} if its graph is a subanalytic subset of $\R^n \times \R$.
\end{definition}
\begin{lemma}\cite[Corollary 1.3.8]{Tamm1981}\label{lemma:subana-func}
 For any finite set $\{f_j\}_{j=1}^p$ of subanalytic functions, $\max_{j} f_j$ and $\min_j f_j$ are also subanalytic. 
\end{lemma}

\begin{lemma}[\L ojasiewicz factorization lemma \cite{BolteDL2006}]\label{L ojasiewicz}
  Let $K$ be a compact set and $f,g: K \to \R$ two continuous subanalytic functions. If $f^{-1}(0) \subset g^{-1}(0)$, then there exist $c>0$ and a positive integer $p$ such that $|g(x)|^p\le c|f(x)|$ for all $x \in  K$.
\end{lemma}

Now we are at the place to give the proof of Proposition \ref{nearby-min-new}.
\begin{proof}[Proof of Proposition \ref{nearby-min-new}]\label{app:explicit-r}
\textbf{Step 1: (compactness).}
We write $f:=f_{\alpha,\beta}$ and $H(Q,t) := d_H(QA+t, B)^2$ unambiguously throughout the proof. Since $x=(Q,t)$ is a critical point of $f$, we have $\frac{\partial f}{\partial t}=0$. \eqref{eq:dfdt} gives
\[t = \sum_{k,l} c_{kl} (b_l - Q a_k).\]
Recall that $0\le c_{kl}\le 1$ and $\sum_{k,l} c_{kl} = 1$. Consequently,
\[\|t\|\le \max_i\|a_i\|+\max_j\|b_j\|.\]
Since $O(n)$ is compact, all critical points of $f$ lie in a common compact subset $K\subset\mathcal M$.

Let 
\[K_\epsilon :=\{x\in K:\mathrm{dist}(x,\mathcal Z)\ge\epsilon\},\]
which is also compact. WLOG, we assume that $K_\epsilon \ne \emptyset$. 

By the compactness and the equivalence of the norms, $K_\epsilon$ has a finite open cover with respect to $d_1$:
\[K_\epsilon \subset \bigcup_{i=1}^m B\left(x_i, \frac{\epsilon}{2}\right),\ \ x_i\in K_\epsilon.\]

Let \[\mathcal{C} = \bigcup_{i=1}^m \overline{B}\left(x_i, \frac{\epsilon}{2}\right),\]
then $\mathcal{C}$ is also compact and contains $K_\epsilon$. Moreover, if $x \in \mathcal{C}$, then
\[\mathrm{dist}(x, \mathcal{Z}) \ge \epsilon - \frac{\epsilon}{2} = \frac{\epsilon}{2},\]
which implies $\mathcal{C} \cap \mathcal{Z} = \emptyset.$

\medskip
\noindent \textbf{Step 2: (subanalyticity).} 
We first claim that $\mathcal{C}$ is subanalytic as in \Cref{def:subanalytic}.

Indeed, each metric ball $B(x_i, \frac{\epsilon}{2})$ is defined by finitely
many real analytic inequalities.
Precisely, $\|Q-Q_i\|_F + \|t-t_i\| \le \frac{\epsilon}{2}$ can be equivalently rewritten as
\begin{align*}
\frac{\epsilon^2}{4} - \|Q-Q_i\|_F^2 - \|t-t_i\|^2 &\ge 0,\\[1mm]
\left(\frac{\epsilon^2}{4}- \|Q-Q_i\|_F^2 -\|t-t_i\|^2\right)^2 &\ge 4\|Q-Q_i\|_F^2 \, \|t-t_i\|^2,
\end{align*}
simultaneously, where $\|\cdot\|_F^2$ and $\|\cdot\|^2$ are all polynomials.

\vspace{2mm}

We define a continuous function $\phi: \mathcal{C}\times[0,1]\to \R$ as
\begin{equation}\phi(x,r):=H(Q,t) - \min_{\substack{\Omega^T = -\Omega \\ \|\Omega\|_F + \|v\| \le 1}} H(Q e^{r\Omega}, t+rv),
\end{equation}
which is motivated by \eqref{eq:tan-space} and records the difference of $H$ after possible perturbation.

The function $\phi$ is subanalytic by \Cref{lemma:subana-func} as follows. $H$ is a finite maximum of finite minima of polynomials. Regarding the second term, matrix exponential is restricted to a compact set, and the minimization is taken over a fixed compact subanalytic set \cite{Tamm1981}. Moreover, taking $(\Omega,v)=(0,0)$ shows that $\phi\ge0$ and $\phi(x,0)=0$. 

\vspace{2mm}

Arbitrarily fix $x=(Q,t)\in\mathcal{C}$ and $r\in(0,1]$. The perturbation
\begin{align*}
 \{(\Omega,v) :\Omega^\top\! =\! -\Omega,\,\|\Omega\|_F + \|v\|\le 1\} &\to \mathcal{M}\\(\Omega,v) &\mapsto (Qe^{r\Omega},t+rv)
\end{align*} has full rank at $(\Omega, v) = (0,0)$.
The Inverse Function Theorem tells that its image contains an open neighborhood of $x$ in $\mathcal M$. 

Since $x\notin\mathcal Z$, this neighborhood contains a point $y$ with $H(y) < H(x)$, who is therefore an admissible perturbation. By the arbitrary of $x$ and $r$, we have that \[\phi(x,r)>0,\ \ \forall\,(x,r)\in \mathcal{C}\times (0,1].\]
In particular, $\phi(x,r)=0$ implies $r=0.$

\medskip
\noindent \textbf{Step 3: (select perturbation radius).} Applying the \L ojasiewicz inequality as \Cref{L ojasiewicz} to $\phi(x,r)$ and $r$ on $\mathcal{C}\times[0,1]$, we obtain constants $c,p>0$ depending only on $A,B,\epsilon$, s.t.
\[ \phi(x,r)\ge c\,r^p.\]
Since we do not know the exact value of $p$, we introduce $\log$ then, whose any $p$-th power grows slower than linear function. Therefore, let
\begin{equation}
r=\frac{1}{\log(1/E)}.
\end{equation}
Since \[\frac{\phi(x,r)}{E}\ge \frac{c}{ E\,\left(\log(1/E)\right)^p} \to\infty,\ \ \text{as }E\downarrow0,\]
there exists $E_0 \in (0,1/e)$ s.t. when $E<E_0$, \[\phi(x,r) > 3E.\]

Let $x \in K_\epsilon \subset \mathcal{C}$ be a critical point of $f$. Choose $(\Omega,v)$ attaining the minimum in $\phi(x,r)$, and define $y=(Qe^{r\Omega},t+rv)$. The approximation bound yields
\[f(y)-f(x) \le H(y) - H(x) + 2E = -\phi(x,r) + 2E \le-E.\]

Finally, 
\begin{align*}
d_1(x,y) &=\|Qe^{r\Omega}-Q\|_F+r\|v\| \\
& \le \int_0^r \|e^{u\Omega}\Omega\|_F\,du
+r\|v\|\\
&= r\bigl(\|\Omega\|_F+\|v\|\bigr)\\
&\le r =\frac{1}{\log(1/E)}.
\end{align*}
\end{proof}

\subsection{Uniquenes of the Minimizer in Example \ref{example2}}\label{app:example2}

As stated in Example \ref{example2}, aiming to provide an application of \Cref{thm}, here we will show that $f_{\alpha,\beta}(\mathrm{id},t)$ has a unique critical point for every $\alpha,\beta>0$, and then they converge to $t^*=3/2$. 

\vspace{2mm}

Fixing $Q=\mathrm{id}$, recall that $f=\frac{1}{\alpha} \log F$, a direct computation gives
\[\frac{F'(t)}{2\alpha} = \sum_{j=1}^3(t-b_j)e^{\alpha(t-b_j)^2} + u_1^{-\alpha/\beta}
\frac{\sum_{j=1}^3(t-b_j)e^{-\beta(t-b_j)^2}}{u_1}. \] 
We also have that
\[u_1^{-\alpha/\beta} \le e^{\alpha(t-b_j)^2}, \quad j=1,2,3.\]

First, we claim that every critical point lies in $(1,3/2)$, as the following cases.

\vspace{1mm}

\noindent \textit{Case I: $t\le0$.} $F'(t)<0$.

\medskip
\noindent \textit{Case II: $0 < t \le 1$.} A termwise estimate gives
\begin{align*}\frac{F'(t)}{2\alpha} &\le t e^{\alpha t^2} + (t-1)e^{\alpha (t-1)^2} + (t-3) e^{\alpha (t-3)^2} + u_1^{-\alpha/\beta} \frac{t\sum_{j=1}^3 e^{-\beta(t-b_j)^2}}{u_1}\\[2mm]
& =  t e^{\alpha t^2} +  (t-1)e^{\alpha (t-1)^2}+ (t-3) e^{\alpha (t-3)^2} + t u_1^{-\alpha/\beta} \\[2mm]
&\le2t e^{\alpha t^2} + (t-3)e^{\alpha(t-3)^2}<0.
\end{align*}
\noindent \textit{Case III: $t\ge 3/2$.} Again by a termwise estimate, we have  $t e^{\alpha t^2}+(t-3)e^{\alpha(t-3)^2}\ge 0$ and
\[\frac{\sum_{j=1}^3(t-b_j)e^{-\beta(t-b_j)^2}}{u_1}+(t-1)=\frac{(2t-1)e^{-\beta t^2}+(2t-2)e^{-\beta(t-1)^2}+(2t-4)e^{-\beta(t-3)^2}}{u_1}>0.\]
Consequently,
\[ \frac{F'(t)}{2\alpha} > 0\]
Thus, $F'(t)<0$ for $t\le1$ and $F'(t)>0$ for $t\ge3/2$. The Intermediate Value Theorem implies our claim.

Next, we show that $F''(t)>0$ on $[1,3/2]$.
Direct differentiation gives
\begin{align*}
\left(u_1^{-\alpha/\beta}\right)''
& = u_1^{-\alpha/\beta} \left[ \frac{\alpha^2}{\beta^2}\left(\frac{u_1'}{u_1}\right)^2 - \frac{\alpha}{\beta}
\left(\frac{u_1''}{u_1} -\left(\frac{u_1'}{u_1}\right)^2\right) \right]\\
&\ge -u_1^{-\alpha/\beta} \frac{\alpha}{\beta} \left(\frac{u_1''}{u_1} - \left(\frac{u_1'}{u_1}\right)^2\right) \\
&\ge  u_1^{-\alpha/\beta}\alpha\left(2-4\beta \frac{e^{-\beta t^2}+4e^{-\beta(t-3)^2}}{u_1}\right).
\end{align*}
For $1\le t\le3/2$, 
$u_1\ge e^{-\beta(t-1)^2}$ shows
\[\frac{e^{-\beta t^2}+4e^{-\beta(t-3)^2}}{u_1} \le e^{-\beta}+4e^{-2\beta},\]
using $\beta e^{-\beta}+4\beta e^{-2\beta}\le3/e$, it follows that
\begin{align*}
F''(t) &= \left(u_1^{-\alpha/\beta}\right)'' + \sum_{j=1}^3 \left(2\alpha+4\alpha^2(t-b_j)^2\right) e^{\alpha(t-b_j)^2}\\
&\ge \alpha u_1^{-\alpha/\beta} \left(2-\frac{12}{e}\right) +2\alpha\sum_{j=1}^3e^{\alpha(t-b_j)^2}\\
&\ge \alpha u_1^{-\alpha/\beta} \left(8-\frac{12}{e}\right)>0.
\end{align*}

Hence $F$ is strictly convex on $[1,3/2]$. Together with the first order estimate, $F$ and therefore $f$, has a unique critical point,
which is its unique global minimizer.


\begin{thebibliography}{9}



\bibitem{AudetBB2025}
C.~Audet, P.-Y. Bouchet, and L.~Bourdin,
\emph{Convergence towards a local minimum by direct search methods with
a covering step},
Optimization Letters \textbf{19} (2025), 211--231.



\bibitem{Boumal2023}
N.~Boumal,
\emph{An Introduction to Optimization on Smooth Manifolds},
Cambridge University Press, Cambridge, 2023.

\bibitem{BoumalAC2019}
N.~Boumal, P.-A. Absil, and C.~Cartis,
\emph{Global rates of convergence for nonconvex optimization on manifolds},
IMA Journal of Numerical Analysis \textbf{39} (2019), no.~1, 1--33.

\bibitem{BolteDL2006}
J. Bolte, A. Daniilidis and A.~S. Lewis, The \L ojasiewicz inequality for nonsmooth subanalytic functions with applications to subgradient dynamical systems, SIAM J. Optim. {\bf 17} (2006), no.~4, 1205--1223. 


\bibitem{CharpiatFK2005}
G.~Charpiat, O.~Faugeras, and R.~Keriven,
\emph{Approximations of shape metrics and application to shape warping
and empirical shape statistics},
Foundations of Computational Mathematics \textbf{5} (2005), no.~1, 1--58.


\bibitem{Chen2012}
X.~Chen,
\emph{Smoothing methods for nonsmooth, nonconvex minimization},
Mathematical Programming \textbf{134} (2012), no.~1, 71--99.


\bibitem{DP2016}
Alberto Dolcetti and Donato Pertici, Skew symmetric logarithms and geodesics on $O_n(\mathbb{R})$, arXiv:1611.00588 [math.DG] (2016).


\bibitem{GarmanjaniV2013}
R.~Garmanjani and L.~N. Vicente,
\emph{Smoothing and worst-case complexity for direct-search methods in
nonsmooth optimization},
IMA Journal of Numerical Analysis \textbf{33} (2013), no.~3, 1008--1028.


\bibitem{huang2021}
X. Huang, G. Mei, J. Zhang, and R. Abbas,
\textit{A comprehensive survey on point cloud registration},
arXiv preprint arXiv:2103.02690, 2021.
\url{https://doi.org/10.48550/arXiv.2103.02690}.

\bibitem{HuttenlocherKR1993}
D.~P. Huttenlocher, G.~A. Klanderman, and W.~J. Rucklidge,
\emph{Comparing images using the Hausdorff distance},
IEEE Transactions on Pattern Analysis and Machine Intelligence
\textbf{15} (1993), no.~9, 850--863.


\bibitem{memoli2008gromov}
F. Mémoli,
``Gromov-Hausdorff Distances in Euclidean Spaces,''
in \textit{2008 IEEE Computer Society Conference on Computer
	Vision and Pattern Recognition Workshops},
IEEE, 2008, pp. 1--8.
doi: 10.1109/CVPRW.2008.4563074.

\bibitem{milnorgroupcurvatures}
J. Milnor,
``Curvatures of left invariant metrics on Lie groups,''
\textit{Advances in Mathematics},
vol. 21, no. 3, pp. 293--329, 1976.
doi: 10.1016/S0001-8708(76)80002-3.


\bibitem{Nesterov2005}
Y.~Nesterov,
\emph{Smooth minimization of non-smooth functions},
Mathematical Programming \textbf{103} (2005), no.~1, 127--152.

\bibitem{Tamm1981}
M. Tamm, Subanalytic sets in the calculus of variation, Acta Math. {\bf 146} (1981), no.~3-4, 167--199.

\bibitem{pymanopt}
J. Townsend, N. Koep, and S. Weichwald,
\textit{Pymanopt: A Python Toolbox for Optimization on Manifolds using Automatic Differentiation},
Journal of Machine Learning Research, vol. 17, no. 137, pp. 1--5, 2016.
\url{http://jmlr.org/papers/v17/16-177.html}





\end{thebibliography}
\end{document}